\documentclass[12pt]{article}
\usepackage[colorlinks,
            linkcolor=blue,
            anchorcolor=green,
            citecolor=blue
            ]{hyperref}
\usepackage{mathrsfs,amssymb,amsfonts}
\usepackage{amsmath,amssymb,latexsym,color}
\usepackage[mathscr]{eucal}
\usepackage[numbers,sort&compress]{natbib}
\usepackage{graphicx}
\usepackage{lipsum}
\def\thefootnote{\fnsymbol{footnote}}
\newtheorem{thm}{Theorem}[section]

\newtheorem{lemma}[thm]{Lemma}

\newtheorem{example}[thm]{Example}

\newtheorem{problem}[thm]{Problem}
\newtheorem{remark}[thm]{Remark}
\newtheorem{Notation}[thm]{Notation}

\newtheorem{con}[thm]{Conjecture}

\newcommand{\proof}{{\it Proof.\quad}}
\newcommand{\qed}{\hfill\Box\medskip}
\renewcommand{\thefootnote}{\arabic{footnote}}
\newcommand{\dm}{{\rm dim}}

\newcommand{\rank}{\operatorname{rank}}
\usepackage{CJK}
\begin{document}
\renewcommand{\abovewithdelims}[2]{
\genfrac{[}{]}{0pt}{}{#1}{#2}}

\title{\bf A proof of the cycle rank conjecture for metric dimension and zero forcing number}

\author{{Shi Chen and Xuanlong Ma\footnote{Corresponding author}}
\medskip
\\
{\small\em School of Science, Xi'an Petroleum University, Xi'an 710065, P. R. China}
\medskip
}

 \date{}
 \maketitle
\newcommand\blfootnote[1]{%
\begingroup
\renewcommand\thefootnote{}\footnote{#1}%
\addtocounter{footnote}{-1}%
\endgroup
}
\begin{abstract}
Given a connected graph $G$, we show that
$\dm(G)\le Z(G)+c(G)$, where $\dm(G)$, $Z(G)$, and $c(G)$ are the metric dimension, zero forcing number, and cycle rank of $G$, respectively.
This provides an affirmative answer to the cycle rank conjecture proposed by Eroh-Kang-Yi (2017).


\end{abstract}

\blfootnote{{\em E-mail addresses:} nuoyoushi@gmail.com (Chen), xuanlma@xsyu.edu.cn (Ma)}

\section{Introduction}\label{pre}
All graphs considered in this paper are finite and simple.
Throughout the paper, let $G$ be an undirected graph with vertex set $V(G)$
and edge set $E(G)$. For $x,y\in V(G)$, we denote by $d_G(x,y)$
the {\it distance} between $x$ and $y$ in $G$.
The {\it degree} of a vertex $x$ in $G$, denoted by $d_G(x)$,
is the number of vertices adjacent to $x$ in $G$.
However, for a vertex $v$ of a digraph $D$, the \emph{out-degree}
$d_D^+(v)$ is the number of arcs with tail $v$, and the
\emph{in-degree} $d_D^-(v)$ is the number of arcs with head $v$. The \emph{cycle rank} (also called the \emph{cyclomatic number})
of a connected graph $G$, denoted by $c(G)$, is the minimum
number of edges that must be removed from $G$ to obtain a tree.
Equivalently,
\[
c(G)=|E(G)|-|V(G)|+1.
\]

A vertex $v\in V(G)$ \emph{distinguishes} two distinct vertices
$x,y\in V(G)$ if $d_G(v,x)\ne d_G(v,y)$.
A set $S\subseteq V(G)$ is called a \emph{metric generator} of $G$
if every pair of distinct vertices of $G$ is distinguished by some vertex in $S$.
A metric generator of minimum cardinality is called a
\emph{metric basis} of $G$, and its cardinality is called the
\emph{metric dimension} of $G$, which is denoted by $\dim(G)$.
The concept of metric dimension was introduced independently in the
1970s by Slater~\cite{Sl} and  Harary and Melter~\cite{Ham}.
It is well known that determining the metric dimension of a graph is NP-hard \cite{Ga}.
The underlying idea is to uniquely identify each vertex of a graph
by its distances to a fixed set of reference vertices.
Metric dimension has since found a wide range of applications,
including robot navigation in networks, chemistry, pattern recognition,
and image processing.
For a comprehensive survey of results on metric dimension and its
applications, see~\cite{Ti}.

Let $G$ be a connected graph, and let
$S\subseteq V(G)$. Initially, color all vertices in $S$ black
and all remaining vertices white. The \emph{color-change rule}
is defined as follows: if a black vertex $u$ has exactly one white
neighbor $v$, then $u$ forces $v$ to become black, denoted by
$u\to v$.
The set $S$ is called a \emph{zero forcing set} of $G$ if all
vertices of $G$ can be colored black by repeated applications of
the color-change rule.
The \emph{zero forcing number} of $G$, denoted by $Z(G)$, is the
minimum cardinality of a zero forcing set of $G$.

Zero forcing sets and the associated zero forcing number were introduced in \cite{Ai} to establish lower bounds on the minimum rank of graphs in various families.
It has since attracted considerable attention due to its close connections with matrix theory, network controllability, and quantum control theory \cite{Bu,Mon}.
Computing the zero forcing number of a graph is NP-hard \cite{Aa,TD}. For example, the authors in \cite{Ka} studied the zero forcing number of graphs with large girth, \(H\)-free graphs for a fixed bipartite graph $H$, and random and pseudorandom graphs. Recently, Cameron et al.~\cite{Ca}
gave an approximation algorithm for zero forcing set.

From a graph-theoretic perspective,
the relationship between the zero forcing number and other graph parameters, particularly the metric dimension, is also of
considerable interest.
In general, the metric dimension and the zero forcing number of a
graph can differ by an arbitrarily large amount. For certain classes
of sparse graphs, such as nontrivial paths and cycles, however,
these two parameters coincide, and every minimum zero forcing set
is a metric basis.
Eroh, Kang, and Yi~\cite{Er} initiated a systematic study of the
relationship between these two parameters. They proved that
$\dim(T)\leq Z(T)$ for every tree $T$ and that
$\dim(U)\leq Z(U)+1$ for every unicyclic graph $U$.
They also constructed an infinite family of graphs for which
$\dim(G)-Z(G)=c(G)$, where $c(G)$ can be arbitrarily large.
Motivated by these results, they proposed the cycle rank conjecture, as follows:

\begin{con}\label{conj-1}{\rm (Cycle Rank Conjecture, \cite[Conjecture 3.12]{Er})}
For a connected graph $G$,
\begin{equation*}
\dm(G)\le Z(G)+c(G).
\end{equation*}
\end{con}

In \cite{Er}, Eroh et al. showed that $\dm(G)\le Z(G)+2c(G)$ if $G$ contains no even cycles.
In \cite{B1,B2}, the authors proved a weaker version of Conjecture~\ref{conj-1}, that is, for every graph $G$, $\dm(G)\le Z(G)+6c(G)$.
It was showed in \cite{B1,B2,Se} that
Conjecture~\ref{conj-1} holds for cactus graphs.

In this paper, we provide an affirmative answer to Conjecture~\ref{conj-1}.

\section{Preliminary results}
Let $G$ be a connected graph and let $S_0$ be a subset of $V(G)$.
Fix a forcing sequence that starts with \(k=|S_0|\) black vertices and eventually colors all vertices of \(G\) black. Let \(F\) be the set of edges along which forces are performed, and let \(X\) be the set of the remaining edges. That is,
\[
F=\{uv:\ u\to v \text{ occurs in the chosen forcing sequence}\},~~
X=E(G)\setminus F.
\]
Orient each edge of \(F\) in the direction of the corresponding force, and denote the resulting arc set by \(\vec{F}\).
A {\it forcing chain} is a maximal directed path in \((V(G),\vec{F})\).
A vertex that neither receives nor performs a force forms a chain of length zero.
The edges in \(X\) are called {\it non-forcing edges}.

The endpoints of every non-forcing edge are called {\it marked vertices} of $G$, and the set of all marked vertices is denoted by
\[
M=\{v\in V(G): v\text{ is an endpoint of some non-forcing edge}\}.
\]
Let \(\mathcal C_X\) denote the set of all connected components of the subgraph \((M,X)\). By the definition of \(M\), the subgraph \((M,X)\) has no isolated vertices. Consequently, every component in \(\mathcal C_X\) contains at least one edge.

Choose an arbitrary orientation of the edges in \(X\). The {\it oriented incidence matrix} of \(X\), denoted by \(B_X\), is the matrix whose rows are indexed by the vertices in \(M\) and whose columns are indexed by the edges in \(X\). For an edge \(uv\) oriented as \(u\to v\), the corresponding column of \(B_X\) is \(e_u-e_v\), where \(e_u\) denotes the standard unit vector in \(\mathbb R^M\) corresponding to the vertex \(u\).

Given a subset \(A\subseteq V(G)\), if a connected component of \(G-A\) is a consecutive subpath of a forcing chain, then it is called an {\it \(A\)-interval}.
For a marked vertex \(p\) on a forcing chain, the two path segments obtained by following the chain forward and backward from \(p\), respectively, until reaching the next marked vertex or an endpoint of the chain, are called the two {\it virtual paths} of \(p\).

We use the following example to illustrate the above definitions.
\begin{figure}[hptb]
  \centering
  \includegraphics[width=9cm]{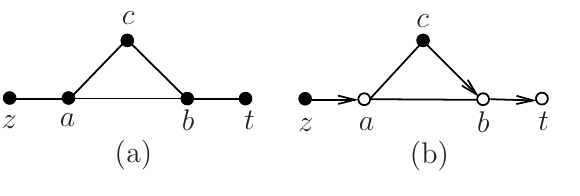}\\
  \caption{A graph and its a forcing sequence}\label{tu-1}
\end{figure}
\begin{example}
Let $G$ be the graph shown in Figure~{\rm \ref{tu-1}(a)}.
Take $S_0=\{z,c\}$. Then a forcing sequence of $G$ is shown in Figure~{\rm \ref{tu-1}(b)}. Then
$$
F=\{za,cb,bt\},~~X=\{ac,ab\},~~M=\{a,b,c\}.
$$
Thus, \((M,X)\) is a path of length $2$, and so
$|\mathcal C_X|=1$.
We orient the two non-forcing edges as \(a\to c\) and \(a\to b\), and order the rows and columns according to \((a,c,b)\) and \((ac,ab)\), respectively. It follows that
$$
 B_X=\begin{pmatrix}
  1&1\\
  -1&0\\
  0&-1
 \end{pmatrix}.
$$
Take $A=\{a\}$. Then the two connected components of \(G-A\) are the isolated vertex \(\{z\}\) and the path \(c-b-t\), both of which are \(A\)-intervals. Starting from the marked vertex \(p=b\) and proceeding along its forcing chain in opposite directions, we encounter the next marked vertex \(c\) in one direction and the chain endpoint \(t\) in the other. Thus, the two virtual paths of \(p\) are \(bc\) and \(bt\).

\end{example}

\begin{lemma}\label{lem:chains}
The following hold:
\begin{itemize}
  \item[{\rm (i)}] The directed graph \((V(G),\vec{F})\) is the disjoint union of \(k\) pairwise vertex-disjoint directed induced paths, where isolated vertices are allowed as paths of length zero.
  \item[{\rm (ii)}] Every non-forcing edge joins two vertices belonging to distinct forcing chains.
  \item[{\rm (iii)}] $|F|=|V(G)|-k$ and $|X|=k+c(G)-1$.
\end{itemize}
\end{lemma}
\proof Write \(D=(V(G),\vec{F})\).
We first observe that every vertex outside \(S_0\) is forced exactly once, whereas no vertex in \(S_0\) is ever forced. Consequently,
\[
d_D^-(v)=
\begin{cases}
0,&v\in S_0,\\
1,&v\in V(G)\setminus S_0.
\end{cases}
\]
Moreover, in this forced process, every black vertex can perform at most one force. It follows that
$
d_D^+(v)\leq 1
$
for every \(v\in V(G)\).
On the other hand, let \(t(v)\) denote the time at which \(v\) becomes black. For every directed edge \(u\to v\) in \(D\), we have $t(u)<t(v)$.
Thus, \(D\) contains no directed cycles.

Since every vertex has indegree and outdegree at most one and \(D\) contains no directed cycles, each connected component of \(D\) is a directed path, where a path of length zero is also allowed. Furthermore, the initial vertices of these paths are precisely the vertices of \(S_0\). Hence, \(D\) is the disjoint union of exactly \(k\) pairwise vertex-disjoint directed paths.

We next show that each of these paths is an induced path in \(G\). Let
\[
P:\quad v_0\to v_1\to\cdots\to v_\ell
\]
be an arbitrary forcing chain. Suppose, to the contrary, that there exist indices \(i,j\) with \(j\geq i+2\) such that
$
v_iv_j\in E(G).
$
Consider the moment when \(v_i\) forces \(v_{i+1}\). Since the vertices along the forcing chain become black successively, both \(v_{i+1}\) and \(v_j\) are white at that moment. However, \(v_i\) is adjacent to both of them, contradicting the fact that \(v_i\) has exactly one white neighbor when it performs the force \(v_i\to v_{i+1}\).
Therefore, no two nonconsecutive vertices of \(P\) are adjacent in \(G\), and hence \(P\) is an induced path.

It now follows that every non-forcing edge joins two vertices belonging to distinct forcing chains. Indeed, if both endpoints belonged to the same forcing chain, then either they would be consecutive vertices, in which case their connecting edge would belong to \(F\), or they would be nonconsecutive vertices, contradicting the fact that the forcing chain is an induced path. This proves (i) and (ii).

Finally, since every vertex outside \(S_0\) is forced exactly once, the total number of forces is \(|V(G)|-k\).
Thus,
$
|F|=|V(G)|-k.
$
As a result,
$$|X|
=|E(G)|-|F|
=|E(G)|-|V(G)|+k
=k+c(G)-1.$$
This proves (iii).
$\qed$

Let \(r\in V(G)\). A path
\[
Q=(r=v_0,v_1,\ldots,v_\ell=t),\qquad \ell\geq 1,
\]
is called a {\it pendant path attached at \(r\)} if
$
\deg_G(v_i)=2~(1\leq i<\ell)
$
and \(\deg_G(t)=1\). The vertex \(t\) is called the {\it leaf endpoint} of \(Q\).
By the degree conditions, the only edge connecting \(V(Q)\setminus\{r\}\) to the rest of \(G\) is \(rv_1\). Consequently, every path from a vertex in \(V(Q)\setminus\{r\}\) to a vertex in \(V(G)\setminus V(Q)\) must pass through \(r\).

Suppose that \(X\neq\varnothing\). We first choose a root vertex \(z\) as follows: if \(G\) has a leaf, let \(z\) be an arbitrary leaf; otherwise, let \(z\) be an arbitrary endpoint of a forcing chain.

For each \(C\in\mathcal C_X\), choose an {\it omitted vertex}  \(o_C\in V(C)\) that is closest to \(z\) in the original graph \(G\), that is,
\[
d_G(z,o_C)=\min_{v\in V(C)}d_G(z,v).
\]
If there are multiple such vertices, choose one arbitrarily. Let \(O\) be the set of these omitted vertices, and let \(R\) consist of the remaining marked vertices. We then define \(A\) by adjoining the root \(z\) to \(R\). Thus,
\begin{equation*}\label{eq:rootchoice}
O=\{o_C:C\in\mathcal C_X\},\qquad
R=M\setminus O,\qquad
A=R\cup\{z\}.
\end{equation*}

We next modify the selection of vertices in \(R\). For each \(r\in R\), if the forcing chain containing \(r\) contains a pendant path attached at \(r\), choose one such path, denoted by \(Q_r\), and replace \(r\) with its leaf endpoint \(t_r\). Let \(\ell_r\) denote the length of \(Q_r\). If no such pendant path exists, retain \(r\) and adopt the convention
\[
Q_r=(r),\qquad t_r=r,\qquad \ell_r=0.
\]

Let \(P\) be the set consisting of the resulting selected vertices together with the root \(z\), and let \(T\) be the union of the vertex sets of the selected pendant paths with their attachment vertices removed. More precisely, we set
\[
P=\{t_r:r\in R\}\cup\{z\},\qquad
T=\bigcup_{r\in R}\bigl(V(Q_r)\setminus\{r\}\bigr).
\]

Throughout the subsequent modifications of \(P\), the root \(z\) and all leaf endpoints \(t_r\) with \(\ell_r>0\) are kept fixed.

\begin{lemma}\label{lem:tail}
With the notation introduced above, the following hold:
\begin{itemize}
  \item[{\rm (i)}] The rows of \(B_X\) indexed by the vertices in \(R\) form a basis for the row space of \(B_X\). Moreover, we have
\begin{equation}\label{eq:rank}
|R|=|M|-|\mathcal C_X|
=\operatorname{rank}B_X\leq |X|.
\end{equation}
This assertion holds regardless of the choice of the omitted vertex in each component of \((M,X)\).
  \item[{\rm (ii)}] Every non-forcing edge has at least one endpoint in \(A\), and every vertex in \(A\) has at most one non-forcing neighbor outside \(A\). Consequently, every connected component of \(G-A\) is an \(A\)-interval. Moreover, we have
\begin{equation}\label{eq:budget}
|A|=\operatorname{rank}B_X+1.
\end{equation}
  \item[{\rm (iii)}] Replacing each \(r\in R\) with \(t_r\) does not increase the number of selected vertices. In particular,
$
|P|\leq |R|+1=\operatorname{rank}B_X+1.
$
Furthermore, if \(x,y\) are distinct vertices of \(G\) with at least one of them belonging to \(T\), then at least one of the selected leaf endpoints \(t_r\) distinguishes \(x\) and \(y\).
For vertices outside \(T\), replacing \(r\) with \(t_r\) preserves their distance comparisons. More precisely, for every \(r\in R\) and every \(w\in V(G)\setminus T\), we have
\begin{equation}\label{eq:distance}
d_G(t_r,w)=\ell_r+d_G(r,w).
\end{equation}
Consequently, for any two vertices \(x,y\in V(G)\setminus T\), their distance vectors with respect to \(P\) are equal if and only if their distance vectors with respect to \(A\) are equal.
\end{itemize}
\end{lemma}
\proof (i) By construction, exactly one vertex is omitted from each connected component of \((M,X)\). Hence,
$
|R|=|M|-|\mathcal C_X|.
$
Applying the rank theorem for oriented incidence matrices (cf. \cite[Theorem 8.3.1]{Go}) to \((M,X)\), we conclude that
$
\operatorname{rank}B_X=|M|-|\mathcal C_X|.
$
Moreover, for each \(C\in\mathcal C_X\), the sum of the rows of \(B_X\) indexed by the vertices of \(C\) is the zero vector. Consequently, the row corresponding to \(o_C\) can be expressed as the negative sum of the remaining rows indexed by \(V(C)\setminus\{o_C\}\). Thus, deleting the row corresponding to \(o_C\) does not change the row space of \(B_X\). It follows that the rows indexed by \(R\) still span the row space of \(B_X\). Since their number is equal to the rank of \(B_X\), they form a basis for its row space. Finally, as the rank of a matrix cannot exceed its number of columns,
\eqref{eq:rank} holds.
Notice that the above argument only requires omitting exactly one vertex from each connected component of \((M,X)\). Therefore, the basis and rank assertions hold regardless of the choice of the omitted vertices.

(ii) Let \(uv\) be an arbitrary non-forcing edge. Its endpoints belong to the same connected component of \((M,X)\). If neither \(u\) nor \(v\) belongs to \(A\), then neither belongs to \(R\), and hence both are omitted vertices of this component, contradicting the fact that exactly one vertex is omitted from each component. Therefore, at least one of \(u\) and \(v\) belongs to \(A\).

Next, let \(r\in A\). Suppose that \(r\) has two distinct non-forcing neighbors \(u\) and \(v\) outside \(A\). Then \(r,u,v\) belong to the same connected component of \((M,X)\). Since \(u,v\notin A\), neither belongs to \(R\), and hence both are omitted vertices of this component, again a contradiction. Thus, every vertex in \(A\) has at most one non-forcing neighbor outside \(A\).

Consequently, deleting \(A\) removes all non-forcing edges, so every edge of \(G-A\) belongs to \(F\). By Lemma~\ref{lem:chains}(i), the components of \((V(G),F)\) are the underlying paths of the \(k\) forcing chains. It follows that every connected component of \(G-A\) is a consecutive subpath of some forcing chain, and hence is an \(A\)-interval.

By the choice of the omitted vertices, if \(z\in M\), then \(z\in O\).
Hence \(z\notin R=M\setminus O\).
It follows from (i) and \(A=R\cup\{z\}\) that
\[
|A|=|R|+1=\operatorname{rank}B_X+1.
\]
This establishes \eqref{eq:budget}.

(iii) Since each vertex \(r\in R\) is replaced by at most one vertex \(t_r\), and the root \(z\) is also included, we have
$
|P|\leq |R|+1=\operatorname{rank}B_X+1.
$
We first show that if \(x,y\) are distinct vertices of \(G\) with at least one of them belonging to \(T\), then some selected leaf endpoint distinguishes them. Without loss of generality, suppose that \(x\in T\). Then there exists \(r\in R\) such that
$
x\in V(Q_r)\setminus\{r\}.
$
Since \(t_r\) is the leaf endpoint of \(Q_r\), we have
\[
d_G(t_r,x)=\ell_r-d_G(r,x)<\ell_r.
\]
If \(y\in V(Q_r)\), then \(x\) and \(y\) are distinct vertices on the same path, and hence their distances from \(t_r\) are different. Otherwise, every path from \(t_r\) to \(y\) must pass through \(r\). Consequently,
\[
d_G(t_r,y)=\ell_r+d_G(r,y)>\ell_r>d_G(t_r,x).
\]
Thus, in either case, \(t_r\) distinguishes \(x\) and \(y\).

We next consider vertices outside \(T\). We claim that, for every \(r\in R\) and every \(w\in V(G)\setminus T\), \eqref{eq:distance} holds.
If \(\ell_r=0\), then \(t_r=r\), and \eqref{eq:distance} is immediate. Suppose that \(\ell_r>0\). Since
$
w\notin V(Q_r)\setminus\{r\},
$
the pendant path property implies that every path from \(t_r\) to \(w\) must pass through \(r\). In particular, a shortest such path must first traverse \(Q_r\) from \(t_r\) to \(r\), which has length \(\ell_r\), and then proceed from \(r\) to \(w\) along a shortest \(r\)-\(w\) path. Thus,
$
d_G(t_r,w)
=d_G(t_r,r)+d_G(r,w)
=\ell_r+d_G(r,w),
$
proving~\eqref{eq:distance}.

Now let \(x,y\in V(G)\setminus T\). For every \(r\in R\), from  \eqref{eq:distance}, it follows that
\[
d_G(t_r,x)=d_G(t_r,y)
\iff \ell_r+d_G(r,x)
=\ell_r+d_G(r,y)\\
\iff d_G(r,x)=d_G(r,y).
\]
Since the root \(z\) remains unchanged in both \(A\) and \(P\), it follows that \(x\) and \(y\) have the same distances to all vertices in \(P\) if and only if they have the same distances to all vertices in \(A\), as desired.
$\qed$

In what follows, if two distinct vertices $x,y$ can not be distinguished by a vertex in $P$,
then this pair of $x,y$
is called an {\it old unresolved pair}.

\begin{lemma}\label{lem:structure}
Let \(P\) be the set constructed from
Lemma~{\rm \ref{lem:tail}(iii)}. Suppose that a pair of distinct vertices $x,y$ is an  old unresolved pair.
Then the following hold:

\begin{enumerate}
\item[{\rm (i)}] \(x,y\notin T\cup M\), and \(x\) and \(y\) lie on the same forcing chain \(I\).

\item[{\rm (ii)}] There exists a vertex \(p\in R\) such that \(x\) and \(y\) lie on the two virtual paths extending from \(p\) in opposite directions along \(I\). Moreover, the two subpaths of \(I\) from \(p\) to \(x\) and from \(p\) to \(y\) are both geodesics in \(G\) and have the same length \(h\geq 1\). In particular,
$
d_G(p,x)=d_G(p,y)=h,
$
and \(p\) is the unique midpoint of \(x\) and \(y\) along \(I\).

\item[{\rm (iii)}] The selected vertex corresponding to \(p\) remains \(p\) itself in \(P\). Consequently, \(p\in P\) and \(p\neq z\).
\end{enumerate}
\end{lemma}
\proof By Lemma~\ref{lem:tail}(iii), we have
$
x,y\notin T.
$
Moreover, for every \(r\in R\) and every \(w\notin T\), we have
$
d_G(t_r,w)=d_G(t_r,r)+d_G(r,w).
$
Since \(x\) and \(y\) have equal distances to \(t_r\), subtracting the common \(d_G(t_r,r)\) yields
$
d_G(r,x)=d_G(r,y).
$
Since the root \(z\) also belongs to \(P\), it follows that \(x\) and \(y\) have equal distances to every vertex in
$
A=R\cup\{z\}.
$
In particular, neither \(x\) nor \(y\) belongs to \(A\), since otherwise that vertex itself would distinguish them. For convenience, write
$
d_G(z,x)=d_G(z,y)=D.
$

For \(a\in A\), consider the condition
\begin{equation}\label{t12}
d_G(z,a)+d_G(a,x)=D.
\end{equation}
Since \(d_G(a,x)=d_G(a,y)\), \eqref{t12} is equivalent to
$
d_G(z,a)+d_G(a,y)=D.
$
Thus, whenever a shortest path from \(z\) to \(x\) passes through \(a\), there is also a shortest path from \(z\) to \(y\) passing through \(a\).
Note that \(z\) itself satisfies \eqref{t12}. Among all vertices \(a\in A\) satisfying \eqref{t12}, choose one that is farthest from \(z\), and denote it by \(p\).
Choose shortest paths from \(z\) to \(x\) and from \(z\) to \(y\), both passing through \(p\). Neither path can contain another vertex of \(A\) after \(p\), since such a vertex would also satisfy \eqref{t12} and would be farther from \(z\) than \(p\), a contradiction.

We claim that both paths, after leaving \(p\), consist entirely of forcing edges. Indeed, every non-forcing edge has at least one endpoint in \(A\). Since neither path contains another vertex of \(A\) after \(p\), if either path uses a non-forcing edge, that edge must be its first edge after \(p\), say \(po_C\), where \(o_C\in O\). Since \(p\) and \(o_C\) are joined by a non-forcing edge, they belong to the same component \(C\) of \((M,X)\). Moreover, the portion of the chosen shortest path from \(z\) to \(o_C\) is also a shortest path. Hence,
\[
d_G(z,o_C)=d_G(z,p)+1>d_G(z,p),
\]
contradicting the choice of \(o_C\) as a vertex of \(C\) closest to \(z\).
Therefore, both paths from \(p\) to \(x\) and \(y\) consist entirely of forcing edges. By Lemma~\ref{lem:chains}, the vertices \(p,x,y\) lie on the same forcing chain, say \(I\). Furthermore, the two subpaths of \(I\) from \(p\) to \(x\) and from \(p\) to \(y\) are geodesics in \(G\), and both have length
\[
h=D-d_G(z,p)\geq 1.
\]
Since \(x\neq y\), these two vertices must lie on opposite sides of \(p\) along \(I\). Consequently, \(p\) is the unique midpoint of \(x\) and \(y\) on \(I\).
By our choice of the root \(z\), it is an endpoint of its forcing chain. Hence \(p\neq z\). Since \(p\in A=R\cup\{z\}\), we conclude
$
p\in R.
$

Next, choose a vertex \(a\in A\) that minimizes the distance to \(x\). Since \(x\) and \(y\) have equal distances to every vertex in \(A\), the same vertex \(a\) also minimizes the distance to \(y\). In particular,
$
d_G(a,x)=d_G(a,y).
$
Neither a shortest \(a\)-\(x\) path nor a shortest \(a\)-\(y\) path can contain another vertex of \(A\) after \(a\), since such a vertex would be closer to \(x\) or \(y\), respectively.

We claim that \(a\in I\). Suppose otherwise. Since \(a\) and \(x\) belong to different forcing chains, any shortest path from \(a\) to \(x\) must use a non-forcing edge. As no other vertex of \(A\) can occur on this path, this edge must be the first edge. The same applies to a shortest path from \(a\) to \(y\).
By Lemma~\ref{lem:tail}(ii), the vertex \(a\) has at most one non-forcing neighbor outside \(A\). Therefore, the two shortest paths must have the same first vertex after \(a\), say \(u\). Since all subsequent edges belong to \(F\), and \(x,y\in I\), we have \(u\in I\). Moreover,
$
d_G(u,x)=d_G(u,y).
$
As \(p\) is the unique midpoint of \(x\) and \(y\) on \(I\), this forces \(u=p\). However, \(u\notin A\), whereas \(p\in A\), a contradiction.

Thus \(a\in I\). Since both shortest paths from \(a\) to \(x\) and \(y\) must then follow the forcing chain \(I\), and their lengths are equal, \(a\) must be the unique midpoint of \(x\) and \(y\) on \(I\). Hence,
$
a=p.
$
In particular, we have that \(p\) is a vertex of \(A\) closest to both \(x\) and \(y\).

We now show that there is no marked vertex on the subpath of \(I\) from \(p\) to \(x\), other than \(p\). Suppose, to the contrary, that there exists a marked vertex \(v\) on this subpath, and let
\[
j=d_G(p,v),\qquad 1\leq j\leq h.
\]
Since \(p\) is a vertex of \(A\) closest to \(x\), and
$
d_G(p,x)=h,
$
we must have \(v\notin A\). Thus \(v\in O\).
Since \(v\in M\), it is incident with some non-forcing edge \(bv\), where \(b\in M\). As \(v\) is the unique omitted vertex in its component of \((M,X)\), we have \(b\in R\).

Consider the path from \(b\) to \(x\) consisting of the edge \(bv\), followed by the subpath of \(I\) from \(v\) to \(x\). Its length is
$
1+(h-j).
$
Since \(p\) is a vertex of \(A\) closest to \(x\), and \(b\in R\subseteq A\), we obtain
\[
h=d_G(p,x)\leq d_G(b,x)\leq 1+h-j.
\]
It follows that \(j=1\) and
$
d_G(b,x)=h.
$
Since \(x\) and \(y\) have equal distances to every vertex in \(A\), we also have
$
d_G(b,y)=h.
$

A shortest path from \(b\) to \(y\) cannot contain another vertex of \(A\) after \(b\), since \(b\) is already a vertex of \(A\) closest to \(y\). Moreover, \(b\) and \(y\) belong to different forcing chains, because \(bv\) is a non-forcing edge and every non-forcing edge joins distinct forcing chains. Thus, this shortest path must first use a non-forcing edge and then follow forcing edges along \(I\).

By Lemma~\ref{lem:tail}(ii), \(b\) has at most one non-forcing neighbor outside \(A\), namely \(v\). Hence, the shortest path must first traverse \(bv\), and then follow \(I\) from \(v\) to \(y\). However, since \(v\) lies on the side of \(p\) containing \(x\), whereas \(y\) lies on the opposite side, this subpath necessarily passes through \(p\in A\), a contradiction.

Therefore, no marked vertex other than \(p\) lies on the subpath of \(I\) from \(p\) to \(x\). By symmetry, the same holds for the subpath from \(p\) to \(y\). Consequently,
$
x,y\notin M,
$
and \(x,y\) lie on the two virtual paths extending from \(p\) in opposite directions along \(I\). This proves (i) and (ii).

It remains to prove (iii). Suppose that, in the construction of \(P\), the vertex \(p\) is replaced by the leaf endpoint \(t_p\) of a pendant path \(Q_p\). Since \(Q_p\) is a pendant path attached at \(p\) and lies on the forcing chain \(I\), it occupies the entire portion of \(I\) extending from \(p\) in one of the two directions, up to the corresponding endpoint of \(I\). Since \(x\) and \(y\) lie on opposite sides of \(p\) along \(I\), at least one of them must belong to
$
V(Q_p)\setminus\{p\}\subseteq T.
$
This contradicts the fact that \(x,y\notin T\).
Therefore, \(p\) is not replaced in the construction of \(P\), and the selected resolving vertex corresponding to \(p\) remains \(p\) itself. Hence,
$p\in P$ and $p\neq z$.
This proves (iii).
$\qed$

Let \(H\subseteq R\) be the set of all vertices that are midpoints of old unresolved pairs. For each \(p\in H\), denote its predecessor and successor along the original forcing direction by \(p^{-}\) and \(p^{+}\), respectively. Thus,
\[
p^{-}\longrightarrow p\longrightarrow p^{+}.
\]
Both vertices exist, since \(p\) is the midpoint of an old unresolved pair whose two vertices lie on the two virtual paths extending from \(p\) in opposite directions.
Note that \(p^{-},p^{+}\notin A\). Let \(C_p\) denote the \(A\)-interval of \(G-A\) containing \(p^+\). For each \(w\in C_p\), let \(a_p(w)\) denote the number of steps along the forcing chain from \(p\) to \(w\) in the direction of the forcing arrows.

\begin{lemma}\label{lem:movement}
The following hold:
\begin{enumerate}
\item[{\rm (i)}] For any \(p\in H\) and \(r\in A\), we have
\begin{equation}\label{eq:fidelity}
d_G(r,p^+)=d_G(r,p^-)=d_G(r,p)+1.
\end{equation}
\item[{\rm (ii)}] After replacing \(p\) with \(p^+\) in \(P\), for any vertex \(w\in V(G)\),
\begin{align}
d_G(p^+,w)&=1+d_G(p,w),&&w\notin C_p,\label{eq:outside}\\
d_G(p^+,w)&=\min\{a_p(w)-1,\ 1+d_G(p,w)\},&&w\in C_p.\label{eq:inside}
\end{align}
Indeed, a walk from \(p^+\) to \(w\) can be obtained by first moving from \(p^+\) to \(p\), and then following a shortest \(p\)-\(w\) path. This walk has length \(1+d_G(p,w)\). We define the number of steps saved by a shortest \(p^+\)-\(w\) path, compared with this walk, as
\begin{equation}\label{eq:Delta}
\Delta_p(w)=d_G(p,w)+1-d_G(p^+,w).
\end{equation}
Clearly, \(\Delta_p(w)\geq 0\). Moreover, by \eqref{eq:outside} and \eqref{eq:inside},
\[
\Delta_p(w)=
\begin{cases}
0,&w\notin C_p,\\[2mm]
\max\{0,d_G(p,w)-a_p(w)+2\},&w\in C_p.
\end{cases}
\]

\item[{\rm (iii)}] The \(A\)-intervals corresponding to distinct midpoints are pairwise disjoint. Consequently, when all midpoints \(p\in H\) are simultaneously replaced by their successors \(p^+\), each vertex belongs to at most one of these \(A\)-intervals.
\end{enumerate}
\end{lemma}
\proof
(i) Fix \(p\in H\), and let \(x,y\) be an old unresolved pair whose midpoint is \(p\). By Lemma~\ref{lem:structure}, \(x,y\) lie on the two virtual paths extending from \(p\) in opposite directions, and
$
d_G(p,x)=d_G(p,y)=h\geq 1.
$
Moreover, for any $r\in A$,
$
d_G(r,x)=d_G(r,y).
$
Let the two virtual paths have lengths \(L_+,L_-\) and endpoints \(v_+,v_-\), respectively. Since no vertex of \(A\) lies in the interior of either virtual path, every path from \(r\in A\) to a vertex on one of these paths must enter it through one of its endpoints. Thus, if \(u\) is at distance \(a\) from \(p\) along a virtual path of length \(L\) ending at \(v\), then
\begin{equation}\label{eq-14}
d_G(r,u)=\min\{d_G(r,p)+a,\ d_G(r,v)+L-a\}.
\end{equation}
Fix \(r\in A\), and put \(C=d_G(r,p)\) and \(D=d_G(r,x)=d_G(r,y)\). Applying \eqref{eq-14} to \(x,y,p^+,p^-\), and using \(h\geq1\), we have
\begin{equation}\label{eq-15}
d_G(r,p^+)=d_G(r,p^-).
\end{equation}
Indeed, if \(D=C+h\), both distances equal \(C+1\); otherwise, both equal
$
\min\{C+1,D+h-1\}.
$

We now claim that \(d_G(r,p^+)>d_G(r,p)\) for every \(r\in A\). Otherwise, choose \(r\in A\) with
$
d_G(r,p^+)\leq d_G(r,p)
$
such that \(d_G(r,p^+)\) is minimum. By \eqref{eq-15}, the same inequality holds with \(p^-\) in place of \(p^+\).
A shortest path from \(r\) to either \(p^+\) or \(p^-\) cannot contain another vertex \(b\in A\). Indeed, by \eqref{eq-15}, we have
$$
d_G(b,p^+)=d_G(b,p^-)=d_G(b,e)<d_G(r,p^+),
$$
where \(e\in\{p^+,p^-\}\) is the endpoint of the chosen path. By the minimality of \(r\), this implies
$
d_G(b,p^+)\geq d_G(b,p)+1.
$
Consequently,
\[
d_G(r,p^+)
\geq d_G(r,b)+d_G(b,p)+1
\geq d_G(r,p)+1,
\]
a contradiction.

Thus, the two shortest paths from \(r\) to \(p^+\) and \(p^-\) contain no other vertex of \(A\). Since every non-forcing edge has an endpoint in \(A\), any non-forcing edge on either path must be its first edge. If \(r\) belongs to the forcing chain containing \(p\), both paths must follow that chain, and their equal lengths force \(r=p\), a contradiction. Otherwise, both paths must start with a non-forcing edge. By Lemma~\ref{lem:tail}, \(r\) has at most one non-forcing neighbor outside \(A\), so the two paths must have the same first vertex. Their remaining portions follow the forcing chain containing \(p\), and their equal lengths force this common first vertex to be \(p\), again a contradiction.

As a result, we conclude
$
d_G(r,p^+)>d_G(r,p).
$
Since \(pp^+\in E(G)\), we also have
$
d_G(r,p^+)\leq d_G(r,p)+1.
$
Combining this with \eqref{eq-15} gives \eqref{eq:fidelity},
as required.

(ii) Let \(w\notin C_p\). Every path from \(p^+\) to \(w\) must meet \(A\). Let \(r\in A\) be the first such vertex on a shortest path. From (i), it follows that
\[
d_G(p^+,w)
=d_G(p^+,r)+d_G(r,w)
=1+d_G(p,r)+d_G(r,w)
\geq 1+d_G(p,w).
\]
The reverse inequality follows by first moving from \(p^+\) to \(p\). Hence, \eqref{eq:outside} holds.

Now suppose that \(w\in C_p\). The unique path within the \(A\)-interval \(C_p\) from \(p^+\) to \(w\) has length \(a_p(w)-1\). Any path leaving \(C_p\) must meet \(A\), and by (i) its length is at least \(1+d_G(p,w)\). Comparing these two possibilities yields \eqref{eq:inside}, as desired.
The remaining part is evidently true.

(iii) Suppose that \(p,q\in H\) and \(C_p=C_q\). Then \(p^+,q^+\) belong to the same \(A\)-interval, which is a consecutive subpath of a forcing chain. Without loss of generality, suppose that \(p^+\) precedes \(q^+\) along the forcing direction. Since the interval contains both vertices, it must also contain the predecessor \(q\) of \(q^+\). However, \(q\in H\subseteq A\), contradicting the fact that \(C_p\) is a component of \(G-A\).

We conclude that \(C_p\neq C_q\) whenever \(p\neq q\). Hence, the \(A\)-intervals corresponding to distinct midpoints are pairwise disjoint. Consequently, when all midpoints are simultaneously replaced by their successors, each vertex belongs to at most one of these intervals.
$\qed$

Simultaneously move each resolving vertex \(p\in H\) in \(P\) one step forward along its forcing chain, from \(p\) to \(p^+\). Denote the resulting vertex set by
\[
P^*=(P\setminus H)\cup\{p^+:p\in H\}.
\]

For any two distinct vertices \(x,y\), let \(D(x,y)\) denote the set of vertices in \(A\) that distinguish \(x\) and \(y\) before this modification; that is,
\[
D(x,y)=\{r\in A:d_G(r,x)\neq d_G(r,y)\}.
\]

\pagebreak[3]
\begin{lemma}\label{lem:separation}
The following hold:
\begin{enumerate}
\item[{\rm (i)}] If \(p\in H\) is the only vertex in \(A\) that distinguishes \(x\) and \(y\) before the modification, then replacing \(p\) with its successor \(p^+\) still distinguishes \(x\) and \(y\). That is,
\begin{equation}\label{eq:onesupport}
D(x,y)=\{p\}
\quad\Longrightarrow\quad
d_G(p^+,x)\neq d_G(p^+,y).
\end{equation}
\item[{\rm (ii)}] If \(x,y\notin T\) are indistinguishable by \(P^*\), then
\[
|D(x,y)|\neq 2.
\]
\item[{\rm (iii)}] Every old unresolved pair is distinguished by at least one vertex in \(P^*\).
\end{enumerate}
\end{lemma}
\proof
We first record an observation for part (ii) and Theorem~\ref{thm}.
Suppose that \(x,y\notin T\) and no vertex of \(P^*\) distinguishes them.
We claim that
\[
D(x,y)\subseteq H,\qquad |D(x,y)|\leq 2.
\]
Indeed, let \(r\in A\setminus H\). If its corresponding resolving vertex remains \(r\), then \(d_G(r,x)=d_G(r,y)\). Otherwise, it is replaced by the leaf endpoint \(t_r\). Since \(x,y\notin T\), we have
\[
d_G(t_r,w)=\ell_r+d_G(r,w),\qquad w\in\{x,y\}.
\]
Thus, \(d_G(r,x)=d_G(r,y)\), and consequently \(r\notin D(x,y)\). That is $D(x,y)\subseteq H$.
Now let \(p\in D(x,y)\). Since \(p^+\in P^*\) does not distinguish \(x,y\), we have
$
d_G(p^+,x)=d_G(p^+,y).
$
It follows that
$
d_G(p,x)-d_G(p,y)
=\Delta_p(x)-\Delta_p(y)\neq0.
$
Hence, at least one of \(\Delta_p(x),\Delta_p(y)\) is positive. By Lemma~\ref{lem:movement}(ii), at least one of \(x,y\) belongs to \(C_p\). Since the intervals \(C_p\), \(p\in H\), are pairwise disjoint by Lemma~\ref{lem:movement}(iii), we obtain
$
|D(x,y)|\leq2.
$

\begin{figure}[!htb]
  \centering
  \includegraphics[width=0.96\linewidth]{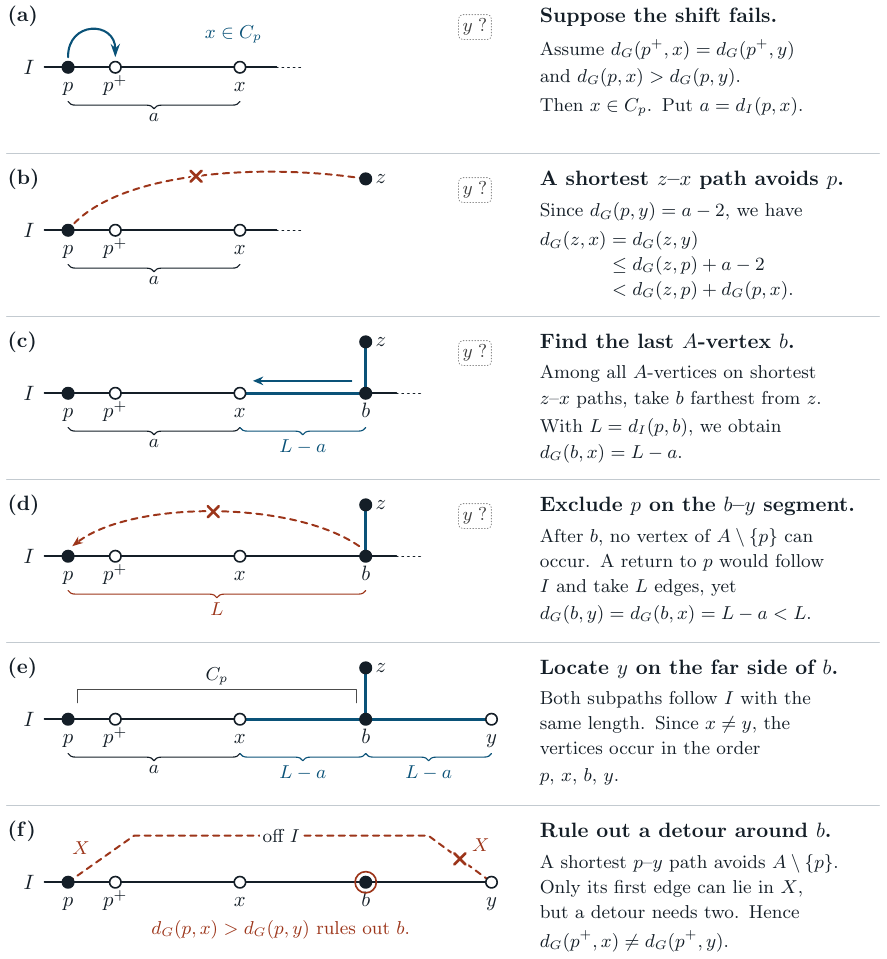}
  \caption{The order of \(p,x,b,y\) along the forcing chain in Lemma~\ref{lem:separation}(i)}\label{tu-2}
\end{figure}

(i) Let \(x,y\) now be arbitrary distinct vertices. Suppose that \(D(x,y)=\{p\}\) for some \(p\in H\), but
\[
d_G(p^+,x)=d_G(p^+,y).
\]
Interchanging \(x,y\) if necessary, assume that
$
d_G(p,x)>d_G(p,y).
$
By the definition of \(\Delta_p\), we see that
$
\Delta_p(x)>\Delta_p(y)\geq0.
$
Thus \(x\in C_p\). Put \(a=a_p(x)\). If \(\Delta_p(y)>0\), then \(y\in C_p\) as well, and
\[
d_G(p^+,x)=a_p(x)-1,\qquad
d_G(p^+,y)=a_p(y)-1.
\]
Their equality would imply \(a_p(x)=a_p(y)\), and hence \(x=y\), a contradiction. Therefore, \(\Delta_p(y)=0\), and
\begin{equation*}\label{eq:oneeq1}
d_G(p^+,x)=d_G(p^+,y)=a-1=1+d_G(p,y),
\qquad d_G(p,y)=a-2.
\end{equation*}
Since \(d_G(p,x)>d_G(p,y)\) and the chain path from \(p\) to \(x\) has length \(a\), we also have
\begin{equation}\label{eq:oneeq2}
d_G(p,x)\in\{a-1,a\}.
\end{equation}
As \(z\in A\setminus\{p\}\) and \(D(x,y)=\{p\}\), we have
$
d_G(z,x)=d_G(z,y)
\leq d_G(z,p)+a-2.
$
In view of \eqref{eq:oneeq2}, no shortest \(z\)-\(x\) path can pass through \(p\).
Figure~\ref{tu-2} illustrates how shortest paths from \(z\) to \(x\) and \(y\) constrain the order of vertices on the forcing chain containing \(p\).

Let \(I\) be the forcing chain containing \(p\).
On any shortest path starting at \(z\), every step from \(A\) to \(V(G)\setminus A\) uses a forcing edge.
Indeed, a non-forcing edge in such a step would have the form \(uo_C\), where \(u\in A\) and \(o_C\) is the omitted vertex of the same component of \((M,X)\). This would give
\[
d_G(z,o_C)=d_G(z,u)+1,
\]
contrary to the choice of \(o_C\).

Among all vertices \(b\in A\) satisfying
\[
d_G(z,b)+d_G(b,x)=d_G(z,x),
\]
choose one farthest from \(z\). Such a vertex exists since \(z\in A\), and \(b\neq p\) since no shortest \(z\)-\(x\) path passes through \(p\).
A shortest \(z\)-\(x\) path through \(b\) has no vertex of \(A\) after \(b\).
The first edge after \(b\) is a forcing edge by the observation above, and all subsequent edges are forcing edges by Lemma~\ref{lem:tail}(ii).
As \(x\in C_p\) lies on \(I\), the path follows \(I\) from \(b\) to \(x\).
Since \(x\in C_p\) and the path avoids \(p\), it enters \(C_p\) from the end opposite \(p\).
Hence \(p,x,b\) occur in this order along \(I\). Put \(L=d_I(p,b)\). As \(D(x,y)=\{p\}\), we have
\begin{equation*}\label{eq:oneeq4}
d_G(b,y)=d_G(b,x)=L-a<L.
\end{equation*}

Since \(d_G(z,x)=d_G(z,y)\), there is also a shortest \(z\)-\(y\) path through \(b\).
If a vertex \(r\in A\setminus\{p\}\) occurred after \(b\) on this path, then
\[
d_G(z,r)+d_G(r,x)=d_G(z,r)+d_G(r,y)=d_G(z,x)
\]
and \(d_G(z,r)>d_G(z,b)\), contrary to the choice of \(b\).

\pagebreak[3]
Suppose that \(p\) occurs after \(b\) on this shortest \(z\)-\(y\) path.
The \(b\)-\(p\) segment has no internal vertex in \(A\).
Since \(p,x,b\) occur in this order on the induced path \(I\), \(b\) and \(p\) are not adjacent.
Thus the first edge of the segment leaves \(A\) and is a forcing edge by the observation above.
Every edge between internal vertices is also a forcing edge, so the vertex immediately before \(p\) on this segment lies on \(I\).
The last edge is therefore a forcing edge as well, by Lemma~\ref{lem:chains}(ii).
The segment would have length \(L\), contradicting \(d_G(b,y)<L\).

Consequently, no vertex of \(A\) occurs after \(b\) on the chosen shortest \(z\)-\(y\) path.
As for the path to \(x\), the entire segment from \(b\) to \(y\) follows \(I\).
The two segments from \(b\) to \(x\) and \(y\) have equal lengths and distinct endpoints.
Thus the order along \(I\) is \(p,x,b,y\).

Finally, consider a shortest \(p\)-\(y\) path. It cannot contain any vertex \(r\in A\setminus\{p\}\), since \(d_G(r,x)=d_G(r,y)\) would then imply
\[
d_G(p,x)\leq d_G(p,r)+d_G(r,x)
=d_G(p,r)+d_G(r,y)=d_G(p,y),
\]
a contradiction. However, the forcing-chain subpath from \(p\) to \(y\) passes through \(b\). Thus, a shortest \(p\)-\(y\) path avoiding \(b\) would have to leave \(I\) and subsequently return to it. This is impossible, since every non-forcing edge has an endpoint in \(A\), and the path cannot contain any vertex of \(A\) other than \(p\).
The contradiction proves that
\eqref{eq:onesupport} holds.

(ii) Suppose that \(x,y\notin T\) and that no vertex of \(P^*\) distinguishes them. Assume, for a contradiction, that
$
D(x,y)=\{p,q\},
$
where \(p,q\in H\) are distinct.

By the observation at the beginning of this proof, each of the intervals \(C_p\) and \(C_q\) contains at least one of \(x,y\). Since these intervals are disjoint, after interchanging \(x\) and \(y\) if necessary, we may assume that
$x\in C_p$ and $y\in C_q$.
Since \(p^+\) and \(q^+\) do not distinguish \(x,y\), the definition of \(\Delta_p\) gives
\[
d_G(p,x)-d_G(p,y)=\Delta_p(x)-\Delta_p(y)>0.
\]
Similarly,
\[
d_G(q,x)-d_G(q,y)=\Delta_q(x)-\Delta_q(y)<0.
\]
Thus,
\begin{equation}\label{eq:sign}
d_G(p,x)>d_G(p,y),
\qquad
d_G(q,x)<d_G(q,y).
\end{equation}

We first observe that a shortest \(p\)-\(y\) path contains no vertex of \(A\) other than \(p\). Indeed, suppose that such a path contains \(r\in A\setminus\{p\}\). If \(r=q\), then, by \eqref{eq:sign}, replacing the \(q\)-\(y\) subpath by a shortest \(q\)-\(x\) path produces a \(p\)-\(x\) walk shorter than \(d_G(p,y)\), contradicting \(d_G(p,x)>d_G(p,y)\). If \(r\neq q\), then \(r\notin D(x,y)\), so
$
d_G(r,x)=d_G(r,y).
$
Replacing the \(r\)-\(y\) subpath by a shortest \(r\)-\(x\) path would give
$
d_G(p,x)\leq d_G(p,y),
$
again a contradiction. By symmetry, a shortest \(q\)-\(x\) path contains no vertex of \(A\) other than \(q\).
We distinguish the following two cases.

\medskip
\noindent {\bf Case 1.} The intervals \(C_p\) and \(C_q\) lie on the same forcing chain.
\medskip

Without loss of generality, suppose that \(p\) precedes \(q\) along the forcing direction. Since \(x\in C_p\) and \(y\in C_q\), the vertices occur in the order
$
p, x, q, y
$
along this chain.
However, every shortest path from \(p\) to \(y\) must avoid \(q\), by the preceding observation. Such a path cannot follow the forcing chain, since the chain subpath from \(p\) to \(y\) passes through \(q\). Nor can it leave this forcing chain and subsequently return to it: every non-forcing edge has an endpoint in \(A\), and the path cannot contain another vertex of \(A\) after \(p\). This is a contradiction.

\medskip
\noindent {\bf Case 2.} The intervals \(C_p\) and \(C_q\) lie on different forcing chains.
\medskip

Let \(I\) and \(J\) be the forcing chains containing \(p,x\) and \(q,y\), respectively.
Since a shortest \(p\)-\(y\) path contains no vertex of \(A\) other than \(p\), it must leave \(I\) through a non-forcing edge incident with \(p\). Moreover, after this first edge, it must follow forcing edges along \(J\). Thus, there exists a non-forcing edge \(pu\), where \(u\in V(J)\), such that the path from \(u\) to \(y\) follows \(J\). Since this path avoids \(q\), the vertices \(u\) and \(y\) lie on the same side of \(q\), namely the side containing \(q^+\).
Similarly, a shortest \(q\)-\(x\) path must begin with a non-forcing edge \(qv\), where \(v\in V(I)\) lies on the same side of \(p\) as \(p^+\).

\begin{figure}[!htb]
  \centering
  \includegraphics[width=0.93\linewidth]{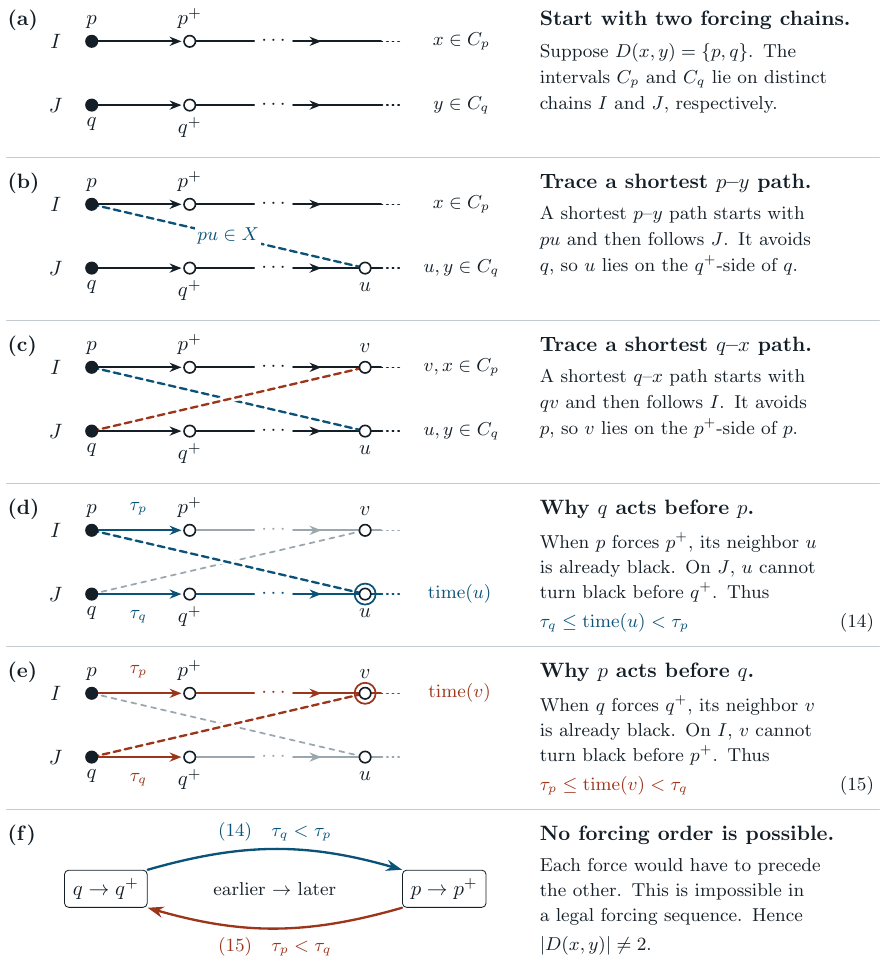}
  \caption{Conflicting constraints on the forcing order in Case~2 of Lemma~\ref{lem:separation}(ii). In (a)--(e), filled vertices indicate membership in \(A\), and dashed edges belong to \(X\). In (f), the arrows indicate the precedence relations required by~\eqref{eq-16} and~\eqref{eq-17}.}\label{tu-3}
\end{figure}

As Figure~\ref{tu-3} shows, the edges \(pu\) and \(qv\) impose incompatible constraints on the original forcing order. Let \(\tau_p\) and \(\tau_q\) denote the times at which \(p\) forces \(p^+\) and \(q\) forces \(q^+\), respectively. For a vertex \(w\), let \(\operatorname{time}(w)\) denote the time at which \(w\) becomes black.

Since \(p\) forces \(p^+\), all other neighbors of \(p\), including \(u\), must already be black. Hence,
$
\operatorname{time}(u)<\tau_p.
$
On the other hand, \(u\) lies on the \(q^+\)-side of \(q\). Therefore, along the forcing chain \(J\), the vertex \(q^+\) must be forced before \(u\) becomes black. Consequently,
\begin{equation}\label{eq-16}
\tau_q\leq\operatorname{time}(u)<\tau_p.
\end{equation}
Similarly, since \(q\) forces \(q^+\), the vertex \(v\) must already be black before time \(\tau_q\). But \(v\) lies on the \(p^+\)-side of \(p\), so it cannot become black before \(p^+\) is forced. Thus,
\begin{equation}\label{eq-17}
\tau_p\leq\operatorname{time}(v)<\tau_q.
\end{equation}
The inequalities \eqref{eq-16} and \eqref{eq-17} are contradictory.
Both cases lead to contradictions. Therefore,
$
|D(x,y)|\neq 2.
$
This completes the proof.

\newpage
(iii) Let \(x,y\) be an old unresolved pair. By Lemma~\ref{lem:structure}, there exists a midpoint \(p\in H\) such that \(x\) and \(y\) lie on the two virtual paths extending from \(p\) in opposite directions, and the corresponding subpaths from \(p\) to \(x\) and \(y\) are geodesics of the same length, say \(\ell\).

Without loss of generality, suppose that the subpaths of the forcing chain from \(p\) to \(x\) and to \(y\) start with the edges \(pp^+\) and \(pp^-\), respectively. Since the subpath from \(p\) to \(x\) contains no other vertex of \(A\), we have
$x\in C_p$ and  $a_p(x)=\ell$.
On the other hand, \(y\notin C_p\).

Since \(x,y\) form an old unresolved pair, their distances to every vertex of \(P\) are equal. In particular,
$
d_G(p,x)=d_G(p,y)=\ell.
$
By Lemma~\ref{lem:movement}(ii), after replacing \(p\) with \(p^+\), we obtain
\[
d_G(p^+,x)=\ell-1,
\qquad
d_G(p^+,y)=\ell+1.
\]
Indeed, the first equality follows from \eqref{eq:inside}, while the second follows from \eqref{eq:outside}.
Thus, \(p^+\) distinguishes \(x\) and \(y\). Since \(p^+\in P^*\), this proves (iii).
$\qed$
\section{Main result}

Let \(G\) be a connected graph. Let \(S_0\) be a minimum zero forcing set of \(G\), and let \(k=|S_0|=Z(G)\). Fix a sequence of legal forces starting from \(S_0\) that eventually colors every vertex of \(G\) black.

The main result of our paper is
the following theorem.

\begin{thm}\label{thm}
$\dm(G)\le |P^*|\le\rank B_X+1\le Z(G)+c(G)$.
\end{thm}
\proof
If \(G=K_1\), it suffices to take \(P^*=\varnothing\). Suppose that \(G\neq K_1\) and \(X=\varnothing\). Then every edge of \(G\) is a forcing edge. By Lemma~\ref{lem:chains} and the connectedness of \(G\), the graph \(G\) is a path. Since the vertices of a path have pairwise distinct distances from either endpoint, taking \(P^*\) to consist of one endpoint yields a resolving set of \(G\). In this case, \(\operatorname{rank}B_X=0\), and hence the required result holds.

In the following, assume that \(X\neq\varnothing\). Construct \(A\) and \(P\) as in Lemma~\ref{lem:tail}. By Lemma~\ref{lem:structure}, every old unresolved pair consists of two vertices lying on opposite sides of a midpoint \(p\) along the same forcing chain, with \(p\in R\cap P\). Let \(H\) be the set of all such midpoints. Simultaneously replace each \(p\in H\) with its successor \(p^+\) along the corresponding forcing chain. Since each replacement involves a single vertex, we have
\begin{equation}\label{eq:Pstar}
P^*=(P\setminus H)\cup\{p^+:p\in H\},\qquad
|P^*|\leq |P|\leq\operatorname{rank}B_X+1.
\end{equation}

We claim that \(P^*\) is a resolving set of \(G\). Suppose, to the contrary, that there exist two distinct vertices \(x,y\) such that
\[
d_G(w,x)=d_G(w,y)
\text{ for every }w\in P^*.
\]
If at least one of \(x,y\) belongs to \(T\), then, by Lemma~\ref{lem:tail}, some selected leaf endpoint distinguishes them. Since all selected leaf endpoints remain fixed throughout the modification, this is a contradiction. Hence, \(x,y\notin T\).

By the counting argument at the beginning of the proof of Lemma~\ref{lem:separation}, every vertex of \(A\) that distinguishes \(x\) and \(y\) must be a midpoint \(p\in H\) such that \(C_p\) contains at least one of \(x,y\). Since the corresponding \(A\)-intervals are pairwise disjoint, we obtain
$D(x,y)\subseteq H$ and $|D(x,y)|\leq 2$.

We consider the following three cases.

\medskip
\noindent {\bf Case 1.} \(D(x,y)=\varnothing\).
\medskip

Then \(x\) and \(y\) have identical distance vectors with respect to \(A\). Since \(x,y\notin T\), Lemma~\ref{lem:tail} implies that they also have identical distance vectors with respect to \(P\). Thus, \(x,y\) form an old unresolved pair. By Lemma~\ref{lem:separation}, \(P^*\) distinguishes them, a contradiction.

\medskip
\noindent {\bf Case 2.} \(D(x,y)=\{p\}\).
\medskip

Then \(p\in H\). By Lemma~\ref{lem:separation},
we have
$
d_G(p^+,x)\neq d_G(p^+,y),
$
contradicting the assumption that \(P^*\) does not distinguish \(x\) and \(y\).

\medskip
\noindent {\bf Case 3.} \(|D(x,y)|=2\).
\medskip

Then we obtain an immediate contradiction to Lemma~\ref{lem:separation}.

Combining the above cases, we deduce that \(P^*\) is a resolving set of \(G\).
Now, by \eqref{eq:Pstar} and Lemma~\ref{lem:chains}, we have
\[
\begin{aligned}
\dim(G)\leq |P^*|\leq\operatorname{rank}B_X+1
\leq |X|+1
=k+c(G)
=Z(G)+c(G).
\end{aligned}
\]
This completes the proof.
$\qed$

As an immediate corollary of Theorem~\ref{thm}, we obtain an affirmative answer to Conjecture~\ref{conj-1}.

\section*{Declaration of competing interest}
The authors declare that they have no known competing financial interests or personal relationships that could have
appeared to influence the work reported in this paper.

\section*{Declaration of AI use} 
ChatGPT was used as an auxiliary tool in developing and verifying the proofs and in preparing Figures~\ref{tu-2} and \ref{tu-3}. All AI-assisted content was carefully reviewed, verified, and edited by the authors, who take full responsibility for the final manuscript.
\section*{Data availability}

No data was used for the research described in the article.

\end{document}